\documentclass[10pt,a4paper]{article}
\usepackage[utf8]{inputenc}
\usepackage{amsmath}
\usepackage{amsfonts}
\usepackage{amssymb}
\usepackage{amsthm}
\usepackage{color}
\usepackage{enumerate}
\usepackage{marvosym}
\usepackage{comment}
\usepackage{tikz-cd}
 \newtheorem{thm}{Theorem}[section]

 \newtheorem*{thm*}{Theorem}
 
 \newtheorem{cor}[thm]{Corollary}

 \theoremstyle{definition}
 
 \theoremstyle{remark}
 \newtheorem{rem}[thm]{Remark}

 \numberwithin{equation}{section}
 
\newcommand{\vertiii}[1]{{\left\vert\kern-0.25ex\left\vert\kern-0.25ex\left\vert #1
  \right\vert\kern-0.25ex\right\vert\kern-0.25ex\right\vert}}

\newcommand{\tr}{\operatorname{Tr}}

\title{The correspondence of algebras and ideals in quantum harmonic analysis}
\author{Robert Fulsche}
\begin{document}
\maketitle
\begin{abstract}
We show that the correspondence theory of quantum harmonic analysis preserves the algebra property in both directions: two corresponding spaces are algebras under pointwise multiplication and operator composition, respectively, if and only if one of them is an algebra. Moreover, we establish a corresponding result for ideals, showing that ideals on the function-space side correspond precisely to one-sided, and hence two-sided, ideals on the operator-space side. As an application, we prove that the resolvent algebra in the sense of Buchholz and Grundling corresponds to the classical resolvent algebra in arbitrary finite dimensions.
\end{abstract}

\section{Introduction}

Let $\mathbb C^{d}$ be considered as a phase space, endowed with the symplectic form $\sigma(z, w) = \operatorname{Im}(z \cdot \overline{w})/t$, where $t > 0$ is fixed. Then, the exponentiated CCR relations can be implemented by a family of unitary operators $W_z$, $z \in \mathbb C^d$, called Weyl operators and acting irreducibly on a Hilbert space $\mathcal H$ and satisfying $W_z W_w = e^{-i\sigma(z, w)}W_{z+w}$. By the theorem of Stone and von Neumann this representation is unique up to unitary equivalence. These facts are the basic cornerstones of many developments in mathematics; among them is the field of quantum harmonic analysis (QHA), originating in the paper \cite{Werner1984}.

In QHA, the key idea is to use the Weyl operators to define an algebra structure on $L^1(\mathbb C^d) \oplus \mathcal T ^1(\mathcal H)$, the direct sum of the integrable functions on $\mathbb C^d$ (with respect to the Lebesgue measure) and the trace class operators on $\mathcal H$, extending the classical convolution product on $L^1(\mathbb C^d)$. More precisely, for $z \in \mathbb C^d$ and $f: \mathbb C^d\to \mathbb C$ and $A \in \mathcal L(\mathcal H)$ we set:
\begin{align*}
    \alpha_z(f) = f(\cdot - z), \quad \alpha_z(A) = W_z A W_z^\ast.
\end{align*}
Further, we let $\beta_-(A) = UAU$, where $U$ is the parity operator. Then, extending the operations
\begin{align*}
    f \ast g(z) &= \int_{\mathbb C^d} f(w) g(z-w)~dw,\quad f, g \in L^1(\mathbb C^d),\\
    f \ast A &= \int_{\mathbb C^d} f(w) \alpha_w(A)~dw, \quad f \in L^1(\mathbb C^d), A \in \mathcal T^1(\mathcal H), \\
    B \ast A(z) &= \tr(B \alpha_z(UAU)), \quad A, B \in \mathcal T^1(\mathcal H),
\end{align*}
bilinearly to $L^1(\mathbb C^d) \oplus \mathcal T^1(\mathcal H)$ turns this space into a commutative Banach algebra. The Gelfand theory of this algebra can be described in terms of the symplectic Fourier transform of the function part and the Fourier-Weyl transform $\mathcal F_W(A)(\xi) = \tr(AW_\xi)$ of the operator part.

As for the classical convolution of functions, also this notion of function-operator convolution can be extended beyond the setting of integrable functions and trace class operators. For example, if $f \in L^1(\mathbb C^d)$ and $A \in \mathcal L(\mathcal H)$ or $f \in L^\infty(\mathbb C^d)$ and $A \in \mathcal T^1(\mathcal H)$, then $f \ast A$ can be defined by the same formula, interpreted in an appropriate weak sense. Further, also the convolution of a trace class function with a bounded operator is defined through the same formula. We refer to the literature \cite{Werner1984, Luef_Skrettingland2018, Fulsche2020} for details on this. As one outcome, $L^\infty(\mathbb C^d) \oplus \mathcal L(\mathcal H)$ can be considered as a Banach module of $L^1(\mathbb C^d) \oplus \mathcal T^1(\mathcal H)$. The essential submodule of this is 
\begin{align*}
    \operatorname{BUC}(\mathbb C^d) \oplus\mathcal C_1(\mathcal H),
\end{align*}
where $\operatorname{BUC}(\mathbb C^d)$ denotes the bounded uniformly continuous functions on $\mathbb C^d$ and $\mathcal C_1(\mathcal H) = \{ A \in \mathcal L(\mathcal H): ~z \mapsto \alpha_z(A) \text{ is } \| \cdot\|_{op}-\text{cont.}\}$. Given closed, $\alpha$-invariant subspaces $\mathcal D_0 \subset \operatorname{BUC}(\mathbb C^d)$ and $\mathcal D_1 \subset \mathcal C_1(\mathcal H)$, we say that they are corresponding to each other if $\mathcal D_0 \oplus \mathcal D_1$ is an $L^1(\mathbb C^d) \oplus \mathcal T^1(\mathcal H)$-submodule of $\operatorname{BUC}(\mathbb C^d) \oplus \mathcal C_1(\mathcal H)$. Equivalently, $\mathcal D_0$ and $\mathcal D_1$ as above are corresponding to each other if and only if $\mathcal T^1(\mathcal H) \ast \mathcal D_0 \subset \mathcal D_1$ and $\mathcal T^1(\mathcal H) \ast \mathcal D_1 \subset \mathcal D_0$. Werner has shown \cite{Werner1984} that for each such $\mathcal D_0$ there is exactly one $\mathcal D_1$ corresponding to it and, vice versa, for each such $\mathcal D_1$ there is exactly one space $\mathcal D_0$ corresponding to it. The respectively other space is given by
\begin{align*}
    \mathcal D_1 = \overline{\mathcal T^1(\mathcal H) \ast \mathcal D_0}, \quad \mathcal D_0 = \overline{\mathcal T^1(\mathcal H) \ast \mathcal D_1}.
\end{align*}
Further, there is a more useful description: If $A \in \mathcal T^1(\mathcal H)$ is regular in the sense that its Fourier-Weyl transform $\mathcal F_W(A)(\xi) = \tr(AW_\xi)$ vanishes nowhere, then
\begin{align*}
    \mathcal D_1 = \overline{A \ast \mathcal D_0}, \quad \mathcal D_0 = \overline{A \ast \mathcal D_1}.
\end{align*}
Besides this, there is the following result:
\begin{thm*}
    Let $\mathcal D_0 \subset \operatorname{BUC}(\mathbb C^d)$ and $\mathcal D_1 \subset \mathcal C_1(\mathcal H)$ be closed, $\alpha$-invariant subspaces corresponding to each other. Further, let $A \in \mathcal T^1(\mathcal H)$ be regular and let $B \in \mathcal C_1(\mathcal H)$. Then, $B \in \mathcal D_1$ if and only if $A \ast B \in \mathcal D_0$.
\end{thm*}
This result is particularly important once one realizes that it can be used to investigate operator theoretic properties of interest. For example, the spaces $C_0(\mathbb C^d$ and $\mathcal K(\mathcal H)$ are corresponding to each other. Picking the right operator $A$, one can write the Berezin transform of the operator $B$ in the form $A \ast B$, hence the above result recovers, as a special case, the compactness criterion from Bauer and Isralowitz \cite{Bauer_Isralowitz2012}.

An important problem, which already showed up in Werner's original paper \cite{Werner1984} is the following: To which extent can properties of $\mathcal D_0$ be translated into properties of its corresponding space $\mathcal D_1$ and vice versa. In particular, Werner asked the \emph{algebra question}: Is $\mathcal D_0$ an algebra (under the pointwise product) if and only if $\mathcal D_1$ is an algebra (under operator composition)?

There are several results in that direction. In \cite[Theorem 3.13]{Fulsche2020}, it was first proven that when $\mathcal D_0$ is a $C^\ast$-algebra (which was further assumed to be invariant under the operation $f \mapsto f(-\cdot)$, which later turned out not to be crucial for the proof), then $\mathcal D_1$ is also a $C^\ast$-algebra. Further, there was a weak form of converse, making use of a semiclassical limit approach. Later, Wu and Zhao \cite[Theorem 2.1]{Wu_Zhao2024} showed that if $\mathcal D_0$ is only a Banach algebra, then $\mathcal D_1$ is already an algebra itself. In \cite[Theorem 5.3]{Fulsche2024} another weak variant of the reverse implication was proven: If $\mathcal D_0$ is dilation invariant and $\mathcal D_1$ is an algebra, then $\mathcal D_0$ also has to be an algebra.

The main contribution of this paper is to establish the converse implication in the algebra correspondence theorem, thereby showing that the correspondence between function spaces and operator spaces preserves the algebra property in both directions. Moreover, we show that the correspondence also preserves the ideal structure in the sense that ideals on the function-space side correspond precisely to one-sided, and hence two-sided, ideals on the operator-space side.

\begin{thm}\label{algebra_theorem}
    Let $\mathcal D_0 \subset \operatorname{BUC}(\mathbb C^d)$ and $\mathcal D_1 \subset\mathcal C_1(\mathcal H)$ be closed, $\alpha$-invariant subspaces corresponding to each other. 
    
    \begin{enumerate}
        \item $\mathcal D_0$ is an algebra (with respect to pointwise multiplication) if and only if $\mathcal D_1$ is an algebra (with respect to operator composition).
        \item If $\mathcal D_0$ and $\mathcal D_1$ are algebras and $\mathcal I_0 \subset \mathcal D_0$ and $\mathcal I_1 \subset \mathcal D_1$ are closed, shift-invariant subspaces corresponding to each other, then $\mathcal I_0$ is an ideal of $\mathcal D_0$ if and only if $\mathcal I_1$ is a left or right ideal of $\mathcal D_1$, if and only if $\mathcal I_1$ is a two-sided ideal of $\mathcal D_1$.
    \end{enumerate}

\end{thm}
For the proof, it will be convenient to work within the setting of the Segal-Bargmann-Fock space, Toeplitz operators and the Berezin transform, notions that we recall now. 
Nevertheless, we want to stress that the theorem we obtain is not a particular statement specifically about Toeplitz operators; these operators are only one of the many facets of quantum harmonic analysis, yet a facet which is rich enough to prove facts about the theory as a whole.
\section{QHA in the Fock space picture}
For $t > 0$ denote by $\mu_t$ the Gaussian measure $d\mu_t(z) = \frac{1}{(\pi t)^d} e^{-\frac{|z|^2}{t}}~dz$ on $\mathbb C^d$. By $F_t^2$ we denote the subspace of $L^2(\mathbb C^d, \mu_t)$ consisting of entire functions. This space $F_t^2$ is usually called the Segal-Bargmann or Fock space. It is well-known that $F_t^2$ is a reproducing kernel Hilbert space. The basic reference on this space is the book \cite{Zhu} by Zhu.

The reproducing kernel functions of $F_t^2$ can be shown to be
\begin{align*}
    K_z(w) = e^{\frac{w \cdot \overline{z}}{t}},
\end{align*}
where the dot denotes the bilinear multiplication, and the normalized reproducing kernels are
\begin{align*}
    k_z(w) = \frac{K_z(w)}{\| K_z\|} = e^{\frac{w \cdot \overline{z}}{t} - \frac{|z|^2}{2t}}.
\end{align*}
Now, the Weyl operators $W_z$ can be realized on $F_t^2$ by
\begin{align*}
    W_z f(w) = f(w-z) k_z(w), \quad z, w \in \mathbb C^d, f \in F_t ^2.
\end{align*}
An important role in the theory play the Toeplitz operators. For $f \in L^\infty(\mathbb C^d)$ the Toeplitz operator with symbol $f$, $T_f$, is defined on $F_t^2$ by $T_f(g) = P(fg)$, where $P$ is the orthogonal projection from $L^2(\mathbb C^d, \mu_t)$ onto $F_t^2$. Further, the Berezin plays an important role in the operator theory: For $A \in \mathcal L(F_t^2)$, its Berezin transform is defined as $\mathcal B(A)(z) = \langle A k_z, k_z\rangle$. Here, $\langle \cdot, \cdot\rangle$ denotes the Hilbert space inner product. Both the Toeplitz operators and the Berezin transform are closely related, which becomes clear from the QHA perspective: If we denote $R_0 = 1 \otimes 1$ (where $1$ denotes the function being constantly one, considered as an element of $F_t^2$), then $T_f = \frac{1}{(\pi t)^d} R_0 \ast f$ and $\widetilde{A} = R_0 \ast A$ in the sense of QHA convolutions \cite{Fulsche2020}. This observation, together with the simple fact that the operator $R_0$ is regular, can be utilized to show that for every $\mathcal D_0 \subset \operatorname{BUC}(\mathbb C^d)$ closed and $\alpha$-invariant the corresponding subspace is $\overline{\{ T_f: ~f \in \mathcal D_0\}}$. We have now gathered all the ingredients we need for the proof of Theorem \ref{algebra_theorem}. 

\begin{proof}[Proof of Theorem \ref{algebra_theorem}]
    The theorem of Wu and Zhao \cite[Theorem 2.1]{Wu_Zhao2024} already shows one of the implications, namely that $\mathcal D_1$ is an algebra when $\mathcal D_0$ is an algebra. Hence, we only need to prove that when $\mathcal D_1$ is an algebra, then $\mathcal D_0$ is also an algebra.

    Let $f, g \in \mathcal D_0$. Then, since $\mathcal D_1$ is an algebra, we know that $T_f T_g \in \mathcal D_1$. Since $\mathcal D_0$ and $\mathcal D_1$ are corresponding to each other, we further know that $\mathcal B(T_f T_g) \in \mathcal D_0$. We calculate this Berezin transform:

    \begin{align*}
        \mathcal B(T_f T_g)(z) &= (T_f T_g k_z)(z)\\
        &= e^{-\frac{|z|^2}{t}} \frac{1}{(\pi t)^d} \int_{\mathbb C^d} f(u) (T_g K_z) (u) e^{\frac{z \cdot \overline{u}}{t} - \frac{|u|^2}{t}}~du\\
        &= e^{-\frac{|z|^2}{t}} \frac{1}{(\pi t)^{2d}} \int_{\mathbb C^d} f(u) \int_{\mathbb C^d} g(v) ~e^{\frac{v \cdot \overline{z} + u \cdot \overline{v} + z \cdot \overline{u} - |v|^2 - |u|^2}{t}}~dv ~du
        \intertext{Substituting $u = z+a$ and $v = z+b$ we get:}
        &=  \frac{1}{(\pi t)^{2d}} \int_{\mathbb C^d} \int_{\mathbb C^d} f(z+a) g(z+b) e^{\frac{a \cdot \overline{b} - |a|^2 - |b|^2}{t}}~da~db
    \end{align*}
    Therefore, we can write 
    \begin{align}\label{formula_berezin_trafo} 
    \mathcal B(T_f T_g)(z) = \int_{\mathbb C^d}\int_{\mathbb C^d} f(z+a)g(z+b)K(a, b)~da~db,
    \end{align}
    where $K(a, b) = \frac{1}{(\pi t)^{2d}} e^{\frac{a \cdot \overline{b} - |a|^2 - |b|^2}{t}}$. Since
    \begin{align*}
        \int_{\mathbb C^d} \int_{\mathbb C^d} |K(a, b)|~da~db &= \frac{1}{(\pi t)^{2d}} \int_{\mathbb C^d} \int_{\mathbb C^d} |e^{\frac{a \cdot \overline{b/2}}{t}}|^2~e^{-\frac{|a|^2}{t}}~da~e^{-\frac{|b|^2}{t}}~db\\
        &= \frac{1}{(\pi t)^d}\int_{\mathbb C^d} \| K_{b/2}\|^2e^{-\frac{|b|^2}{t}}~db\\
        &= \frac{1}{(\pi t)^d} \int_{\mathbb C^d} e^{\frac{|b|^2}{4t} - \frac{|b|^2}{t}}~db\\
        &= \frac{1}{(\pi t)^d} \int_{\mathbb C^d} e^{-\frac{3}{4} \frac{|b|^2}{t}}~dt < \infty,
    \end{align*}
    we see that $K \in L^1(\mathbb C^{2d})$ (with respect to the Lebesgue measure). Note that we can write
\begin{align*}
    K(a, b) = K(X) = e^{-X^T A X},
\end{align*}
where we write $X = (\operatorname{Re}(a), \operatorname{Im}(a), \operatorname{Re}(b), \operatorname{Im}(b)) \in \mathbb R^{4d}$ and
\begin{align*}
    A = \frac{1}{t} \begin{pmatrix}
        I & 0 & -\frac{1}{2}I & \frac{1}{2}I\\
        0 & I & -\frac{i}{2} I & -\frac{1}{2} I\\
        -\frac{1}{2}I & - \frac{i}{2}I & I & 0\\
        \frac{i}{2} I & -\frac{1}{2} I & 0 & I
    \end{pmatrix}.
\end{align*}
    In this matrix, $I$ denotes the identity matrix on $\mathbb R^d$. Now, since $A$ is complex symmetric and $\operatorname{Re}(A)$ is positive definite, the standard formula for complex Gaussian integrals shows for the Fourier transform of $K(X)$:
    \begin{align*}
        \widehat{K}(\Theta) = \int_{\mathbb R^{4d}} K(X) e^{-iX\cdot \Theta}~dX = \frac{1}{t^{2d}\sqrt{\det(A)}}e^{\frac{1}{4} \Theta^T A^{-1} \Theta}.
    \end{align*}
    The precise form of the Fourier transform is not important, the key observation is that $\widehat{K}(\Theta) \neq 0$ for every $\Theta \in \mathbb R^{4d} \cong \mathbb C^{2d}$. By Wiener's approximation theorem, linear combinations of translates of $K$, i.e., functions of the form $\sum_{j=1}^N c_j K(\cdot + u_j, \cdot + v_j)$, where $N \in \mathbb N$, $c_j \in \mathbb C$ and $u_j, v_j \in \mathbb C^d$, are dense in $L^1(\mathbb C^{2d})$. From $\mathcal B(T_f T_g) \in \mathcal D_0$ and the fact that $\mathcal D_0$ is invariant under shifts, we also get that $\mathcal B(T_{\alpha_u(f)} T_{\alpha_v(g)}) \in \mathcal D_0$. Writing this out with Equation \eqref{formula_berezin_trafo} shows that for every $u, v \in \mathbb C^d$ we have
\begin{align*}
    &\int_{\mathbb C^d} \int_{\mathbb C^d} K(a, b)f(\cdot - u + a)g(\cdot - v + b)~da~db \\
    &= \int_{\mathbb C^d} \int_{\mathbb C^d} K(a+u, b+v) f(\cdot + a) g(\cdot + b)~da~db \in \mathcal D_0,
\end{align*}
where the integral has to be interpreted as a Bochner integral in $\mathcal D_0$. Since $\mathcal D_0$ is also a linear space, we conclude that
\begin{align*}
    \int_{\mathbb C^d} \int_{\mathbb C^d} \sum_{j=1}^N c_j K(a+u_j, b+v_j) f(\cdot + a)g(\cdot +b)~da~db \in \mathcal D_0
\end{align*}
for every $N \in \mathbb N$, $c_j \in \mathbb C$ and $u_j, v_j \in \mathbb C^d$. As the next observation, we add that the map
\begin{align*}
   L^1(\mathbb C^{2d}) \ni h \mapsto \int_{\mathbb C^d} \int_{\mathbb C^d} h(a, b) f(\cdot + a)g(\cdot+b)~da~db
\end{align*}
is continuous from $L^1(\mathbb C^{2d})$ to $\mathcal D_0$. Combining these observations, we conclude that 
\begin{align*}
    \int_{\mathbb C^d} \int_{\mathbb C^d} h(a, b) f(\cdot + a) g(\cdot +b)~da~db \in \mathcal D_0
\end{align*}
for every $h \in L^1(\mathbb C^{2d})$. Upon letting now $(e_\gamma)_{\gamma \in \Gamma}$ be a bounded approximate identity of $L^1(\mathbb C^{2d})$, we can conclude that with uniform convergence:
\begin{align*}
    \mathcal D_0 \ni \int_{\mathbb C^d} \int_{\mathbb C^d} e_\gamma(a, b) f(\cdot+a) g(\cdot + b)~da~db \overset{\gamma \in \Gamma}{\longrightarrow} f g.
\end{align*}
Since $\mathcal D_0$ is closed, this shows that $fg \in \mathcal D_0$ and therefore concludes the proof for the statement on algebras.

Regarding the statement on ideals, Wu and Zhao also prove that if $\mathcal I_0$ is an ideal of $\mathcal D_0$, then $\mathcal I_1$ is a two-sided ideal of $\mathcal D_1$. Assume now that $\mathcal I_1$ is, say, a left-ideal of $\mathcal D_1$. Then, for $f \in \mathcal D_0$ and $g \in \mathcal I_0$ we have that $T_f \in \mathcal D_1$ and $T_g \in \mathcal I_1$. Since $\mathcal I_1$ is assumed to be a left ideal, we see that $T_f T_g \in \mathcal I_1$. Therefore, $\mathcal B(T_f T_g) \in \mathcal I_0$. Now, we can conclude, using the same ideas as for the algebra-part of the proof, that $fg \in \mathcal I_0$. Hence, $\mathcal I_0$ is a left ideal. Since $\mathcal I_0$ is commutative, it is a two-sided ideal. By the result of Wu and Zhao, $\mathcal I_1$ therefore has to be a two-sided ideal. Analaogously one concludes the result if $\mathcal I_1$ is a right ideal.
\end{proof}
\begin{cor}
    Let $\mathcal D_1 \subset \mathcal C_1(\mathcal H)$ be a closed, shift-invariant subalgebra. Then, every closed, shift-invariant one-sided ideal of $\mathcal D_1$ has to be a two-sided ideal.
\end{cor}

\section{Application to the resolvent algebra}

The resolvent algebra, introduced by Buchholz and Grundling \cite{Buchholz_Grundling2008} as an alternative to the CCR algebra, provides a $C^*$-algebraic framework for the canonical commutation relations. In \cite{Bauer_Fulsche2023}, Bauer and the author studied the resolvent algebra in its Fock--Bargmann representation and investigated its corresponding function space in the sense of Werner's correspondence theory.

It was shown that, in complex dimension one, the resolvent algebra corresponds to the classical resolvent algebra. Whether this correspondence holds in arbitrary finite dimensions was left as an open problem. We now show that our algebra theorem provides an affirmative answer.

As above, we consider $\mathbb C^d$ equipped with the same symplectic form as before, which we now denote as $\sigma_t(z, w) = \frac{\operatorname{Im}(z \cdot \overline{w})}{t}$ to be more concise with the notation in \cite{Bauer_Fulsche2023}. 

We denote by $\mathcal R(\mathbb C^n,\sigma_t)$ the resolvent algebra in its Fock--Bargmann representation on $F_{t}^2$.

The classical resolvent algebra is the $C^*$-subalgebra of $\operatorname{BUC}(\mathbb C^n)$ defined by

\[
\mathcal R_{\mathrm{cl}} = C^*\left( \left\{ (\lambda-2i\sigma_{\mathbf t}(\cdot,z))^{-1}: z\in\mathbb C^d,\, \lambda\in\mathbb C\setminus i\mathbb R \right\} \right).
\]

Here, $C^*(S)$ denotes the closed $C^*$-algebra generated by a set $S$. As established in \cite{Bauer_Fulsche2023}, the resolvent algebra $\mathcal R(\mathbb C^d,\sigma_{\mathbf t})$ is a closed, translation-invariant $C^*$-subalgebra of $\mathcal C_1(F_{t}^2)$. Consequently, the correspondence theorem provides a unique closed, translation-invariant subspace $\mathcal D_0^{t} \subseteq\operatorname{BUC}(\mathbb C^d)$ such that

\[
\mathcal R(\mathbb C^d,\sigma_{\mathbf t})
=
\overline{
\{T_f \in \mathcal L(F_t^2): f\in\mathcal D_0^{\mathbf t}\}
}^{\|\cdot\|_{\mathrm{op}}}.
\]

We can now resolve the question raised in \cite{Bauer_Fulsche2023}. 

\begin{thm}

For every $d\in\mathbb N$ and every $t > 0$, the resolvent algebra $\mathcal R(\mathbb C^d,\sigma_{t})$ corresponds to the classical resolvent algebra $\mathcal R_{\mathrm{cl}}$.

Equivalently,
\[
\mathcal R(\mathbb C^d,\sigma_{\mathbf t})
=
\overline{
\{T_f: f\in\mathcal R_{\mathrm{cl}}\}
}^{\|\cdot\|_{\mathrm{op}}}.
\]

\end{thm}
\begin{proof}
We establish the assertion by proving the two inclusions separately. The first inclusion was already obtained in \cite{Bauer_Fulsche2023}, whereas the reverse inclusion is the new part and relies essentially on Theorem \ref{algebra_theorem}.

Let $\mathcal D_0^{t}$ be the closed, translation-invariant function space corresponding to $\mathcal R(\mathbb C^d,\sigma_{t})$. We first show that

\[
\mathcal D_0^{t}
\subseteq\mathcal R_{\mathrm{cl}}.
\]

By Lemma 5 of \cite{Bauer_Fulsche2023}, 

\[
\mathcal R(\mathbb C^d,\sigma_{t})
\subseteq
\mathcal T(\mathcal R_{\mathrm{cl}}),
\]

where $\mathcal T(\mathcal R_{\mathrm{cl}})$ denotes the $C^*$-algebra generated by the Toeplitz operators with symbols in $\mathcal R_{\mathrm{cl}}$.

Since $\mathcal R_{\mathrm{cl}}$ is a closed, translation-invariant algebra, the algebra theorem implies that

\[
\mathcal T^{\mathbf t}(\mathcal R_{\mathrm{cl}})
=
\overline{
\{T_f^{\mathbf t}:f\in\mathcal R_{\mathrm{cl}}\}
}^{\|\cdot\|_{\mathrm{op}}}.
\]

The order-preserving property of the correspondence therefore yields

\[
\mathcal D_0^{\mathbf t}
\subseteq\mathcal R_{\mathrm{cl}}.
\]

 We note that this inclusion has already been known in \cite{Bauer_Fulsche2023}. It is the reverse inclusion where the newly proven implication in the algebra theorem is uzilized.

For the reverse inclusion, observe that  $\mathcal R(\mathbb C^d,\sigma_{t})$ is a $C^*$-algebra. Hence, by our algebra theorem, $\mathcal D_0^{\mathbf t}$ is an algebra. Since the correspondence also preserves adjoints, $\mathcal D_0^{\mathbf t}$ is in fact a $C^*$-algebra.

Now fix $z\in\mathbb C^d$ and $\lambda\in\mathbb C\setminus i\mathbb R$. Since every one-dimensional isotropic subspace of a finite-dimensional symplectic vector space is contained in a Lagrangian subspace, we may choose a Lagrangian subspace $V$ of $\mathbb C^d$ containing $z$. Following \cite{Bauer_Fulsche2023}, let

\[
\mathcal R_V
=
C^*\left(
\left\{
R(\mu,w):
w\in V,\,
\mu\in\mathbb C\setminus i\mathbb R
\right\}
\right)
\]

and

\[
\mathcal R_{\mathrm{cl},V}
=
C^*\left(
\left\{
(\mu-2i\sigma_{\mathbf t}(\cdot,w))^{-1}:
w\in V,\,
\mu\in\mathbb C\setminus i\mathbb R
\right\}
\right).
\]

By Theorem 7 of \cite{Bauer_Fulsche2023}, these spaces correspond to each other, i.e.,

\[
\mathcal R_V
=
\overline{
\{T_f:
f\in\mathcal R_{\mathrm{cl},V}\}
}^{\|\cdot\|_{\mathrm{op}}}.
\]

Since

\[
\mathcal R_V
\subseteq
\mathcal R(\mathbb C^n,\sigma_{t}),
\]

the order-preserving property of the correspondence implies

\[
\mathcal R_{\mathrm{cl},V}
\subseteq\mathcal D_0^{t}.
\]

In particular,

\[
(\lambda-2i\sigma_{t}(\cdot,z))^{-1}
\in\mathcal D_0^{t}.
\]

As $z$ and $\lambda$ were arbitrary, $\mathcal D_0^{t}$ contains every generator of $\mathcal R_{\mathrm{cl}}$. Since $\mathcal D_0^{t}$ is a $C^*$-algebra, we conclude that

\[
\mathcal R_{\mathrm{cl}}
\subseteq\mathcal D_0^{t}.
\]

Combining both inclusions gives

\[
\mathcal D_0^{t}
=
\mathcal R_{\mathrm{cl}},
\]

which proves the assertion.
\end{proof}

\begin{rem}

The preceding theorem resolves the open problem stated in \cite{Bauer_Fulsche2023} concerning the correspondence between the classical and quantum resolvent algebras in higher dimensions.

The essential new ingredient is the fact that the function space corresponding to a closed, 
translation-invariant operator algebra is itself an algebra. Indeed, the results of \cite{Bauer_Fulsche2023} already imply that the corresponding function space contains all  classical resolvent generators. Our algebra theorem allows us to pass from these individual generators to the entire classical resolvent algebra.
\end{rem}

\bibliographystyle{amsplain}
\bibliography{References}

%\bigskip
%
%\noindent
\noindent Robert Fulsche\\
\href{fulsche@math.uni-hannover.de}{\Letter fulsche@math.uni-hannover.de}\\
Hannover\\
GERMANY

% ------------------------------------------------------------------------
\end{document}